\documentclass[12pt,a4paper]{article}
\usepackage{preamble}

\title{Typical compact set is Haar null and Haar meager}
\author{Anett Imolay-Kocsis, Máté Pálfy}
\date{}

\newtheorem*{typical}{Theorem~\ref{thm:typical}}

\newtheorem*{algebraic condition}{Theorem~\ref{th:sufficient}}

\begin{document}

\maketitle

\bgroup
\renewcommand{\thefootnote}{}%
\footnotetext{Both authors were supported by the National Research, Development and Innovation Office -- NKFIH, grants no.~146922,~124749,~129211,~152822. The second author was also supported by HAS Momentum Grant 2022-58.}
\egroup

\begin{abstract}
   We prove that every uncountable Polish group $G$ contains an uncountable compact set that is both Haar null and Haar meager. We establish a general sufficient condition for these two properties. Namely, a Borel set $A\subseteq G$ is both Haar null and Haar meager whenever $ab^{-1}c\neq d$ for all pairwise distinct $a,b,c,d\in A$. As a consequence, the family of compact subsets of $G$ that are both Haar null and Haar meager is comeager in the Vietoris hyperspace $\mathcal K(G)$. We have used GPT Sol 5.6 to obtain some of these results.
\end{abstract}

\section{Introduction}

The Haar measure is a well-known generalization of the Lebesgue measure for locally compact topological groups. For Polish groups that are not locally compact, there is no Haar measure, but J.P.R. Christensen introduced a generalization of sets with Haar measure zero in \cite{christensen1972sets}, namely the so-called \textit{Haar null} sets.
\begin{defi}\label{def:haarnull}
    Let $G$ be a Polish group. We say that $A\subseteq G$ is \textit{Haar null} if there is a Borel set $B\supseteq X$ and a Borel probability measure $\mu$ such that $\mu(gBh)=0$ for all $g,h\in G$.
\end{defi}

The notion of a set being meager remains meaningful in non-locally compact Polish groups, however, it is not a very good dual of Haar null sets. For example, there is no Fubini-type theorem for the Haar null sets which could be the dual of Kuratowski-Ulam theorem. Also, the $\sigma$-ideal of Borel Haar null sets is not ccc, when the group has a two-sided invariant metric and not locally compact. Thus U. B. Darji introduced in \cite{darji2013haar} the concept of Haar meager sets. 

\begin{defi}\label{def:haarmeager}
Let $G$ be a Polish group. A set $A \subseteq G$ is called \emph{Haar meager}, if there is a Borel set $B $ with $B \supseteq A$ and a compact metric space $K$ with a continuous function $f:K \longrightarrow G$ such that $f^{-1}(gBh)$ is meager in $K$ for every $g,h \in G$. The system of Haar meager sets will be denoted by $\mathcal{HM}(G)$.
\end{defi}

A well-known open (see e.g. \cite{elekes2020haar}, Question 6.4.1) question is that whether every compact $C \subseteq G$ is Haar null and Haar meager for an arbitrary non-locally compact Polish $G$. We have some evidence for the positive answer.

\begin{typical}\label{thm:typical}
    Let $\mathcal{K}(G)$ denote the nonempty compact subsets of $G$ equipped with the Vietoris-topology, then $\{K \in \mathcal{K}(G) \mid K \text{ is Haar null and Haar meager}\}$ is comeager in $\mathcal{K}(G)$.
\end{typical}

This main tool that we are going to apply is a sufficient algebraic condition for a Borel set to be Haar null, respectively Haar meager. We recall, that there existed results similar to this in the literature, e.g the classical result of Steinhaus. Dodos in \cite{dodos2009steinhaus} extended the Steinhaus theorem for abelian Polish groups, where left Haar null and Haar null sets coincide. We prove the following for arbitrary Polish groups.

\begin{algebraic condition}\label{th:sufficient}
  Let $G$ be an uncountable Polish group, and $A$ be a Borel subset with the property that
  \begin{equation}\label{eq:no-solution}
  ab^{-1}c\neq d \qquad \text{whenever } a,b,c,d\in A \text{ are pairwise distinct.}
\end{equation}
  Then $A$ is both Haar null and Haar meager.  
\end{algebraic condition}

We have used GPT Sol 5.6 to obtain the result for Haar null sets in Theorem \ref{th:sufficient}. The other results in this note are due to the authors.

\section{Proof of the main result}

\begin{theorem}\label{th:sufficient}
  Let $G$ be an uncountable Polish group, and $A$ be a Borel subset with the property that
  \begin{equation}\label{eq:no-solution}
  ab^{-1}c\neq d \qquad \text{whenever } a,b,c,d\in A \text{ are pairwise distinct.}
\end{equation}
  Then $A$ is both Haar null and Haar meager.  
\end{theorem}

\begin{proof}
    We begin by proving that $A$ is not Haar null. Choose any atomless Borel probability measure $\nu$ on $G$, and put
\[
  \mu=\nu*\nu, \qquad
  \mu(A)=\int_G\int_G \mathbf{1}_A(xy)\,d\nu(y)\,d\nu(x).
\]
We show that $\mu(A)=0$. Suppose for a contradiction that this is not the case. Then by the definition $\mu(A)=\int_G \nu(x^{-1}A)\,d\nu(x) > 0$. Thus we have that $$\nu\left(\{x \in G \mid \nu(x^{-1}A)>0\}\right)>0,$$ therefore there exists $n \in\omega$ such that $\nu\left(\{x \in G\mid  \nu(x^{-1}A) > \frac{1}{n+1}\}\right)>0$. Since $\nu$ is atomless and finite, there exist distinct $x,x'$ for which
\[
  \nu(x^{-1}A\cap x'^{-1}A)>0.
\]
Choose $y \in x^{-1}A\cap x'^{-1}A$, and then choose
\[
  y'\in (x^{-1}A\cap x'^{-1}A)\setminus\{y,\ x^{-1}x'y,\ (x')^{-1}xy\}.
\]
This is again possible because the intersection has positive measure and $\nu$ is atomless. The
four elements
\[
  a=xy,\qquad b=x'y,\qquad c=x'y',\qquad d=xy'
\]
belong to $A$, are pairwise distinct, and satisfy
\[
  ab^{-1}c=(xy)(x'y)^{-1}(x'y')=xy'=d,
\]
contradicting~\eqref{eq:no-solution}.
 
Finally, property~\eqref{eq:no-solution} is preserved by every two-sided
translation, since
\[
  (gah)(gbh)^{-1}(gch)=g(ab^{-1}c)h.
\]
Therefore every $gAh$ satisfies~\eqref{eq:no-solution}, so the same measure
$\mu$ gives that $\mu(gAh)=0$ for every $g,h\in G$. Thus $A$ is Haar null.

Now we prove that $A$ is Haar meager. First, fix a compact set $K \subseteq G$ homeomorphic to the Cantor set and let
$$
f:K \times K \to G, \quad (g,h) \mapsto gh. 
$$
    
We show that $f^{-1}(A)$ is meager. Suppose $f^{-1}(A)$ is not meager, then by Kuratowski-Ulam $\{x \in K \mid f^{-1}(A)_x \text{ is not meager}\}$ is not meager. Since $K$ is second countable and has no isolated points, we can fix $x \neq x'$ such that $f^{-1}(A)_x \cap f^{-1}(A)_{x'}$ is also not meager.

Similarly as in the previous case, choose $y \in f^{-1}(A)_x \cap f^{-1}(A)_{x'}$ and then choose $y'\in (f^{-1}(A)_x\cap f^{-1}(A)_{x'})\setminus\{y,\ x^{-1}x'y,\ (x')^{-1}xy\}.$ 
The four elements $$a=xy,\qquad b=x'y,\qquad c=x'y',\qquad d=xy'$$ belong to $A$, are pairwise distinct, and satisfy $$ab^{-1}c=(xy)(x'y)^{-1}(x'y')=xy'=d,$$
contradicting~\eqref{eq:no-solution}. Using the same argument as before, we can conclude that $f^{-1}(gAh)$ is meager for every $g,h\in G$. Thus $A$ is Haar meager too.
\end{proof}

\begin{theorem}\label{thm:typical}
    Let $\mathcal{K}(G)$ denote the nonempty compact subsets of $G$ equipped with the Vietoris-topology, then $\{K \in \mathcal{K}(G) \mid K \text{ is Haar null and Haar meager}\}$ is comeager in $\mathcal{K}(G)$.
\end{theorem}
\begin{proof}
    It is enough to show that the typical compact set satisfies (\ref{eq:no-solution}). Since $G$ is uncountable, it has no isolated points. Then the relation
\[
  R=\{(a,b,c,d)\in G^4 : ab^{-1}c=d\}
\]
is closed and nowhere dense, as the first
three coordinates determine the fourth. The
Kuratowski-Mycielski theorem (see \cite[Theorem 19.1]{kechris2012classical}) gives a comeager set of compact sets $K$ for which $(K)^4=\{(x_0,x_1,x_2,x_3)\in K^4: x_i\neq x_j \text{ if } i\neq j \}$ does not intersect $R$. Thus every member of this family satisfies (\ref{eq:no-solution}), therefore by Theorem \ref{th:sufficient} is Haar null and Haar meager.
\end{proof}

In particular, we get the following interesting corollaries of the main result.

\begin{cor}\label{thm:cpt_haar_null}
     Let $G$ be an uncountable Polish group. Then there exists an uncountable Haar null set $C$ in $G$.        
\end{cor}

\begin{cor}\label{thm:cpt_haar_meager}
     Let $G$ be an uncountable Polish group. Then there exists an uncountable Haar meager set $C$ in $G$.
\end{cor}

\bibliographystyle{acm}
\bibliography{biblio}

\vspace{1cm}

\noindent
\textsc{Anett Imolay-Kocsis}\\

\textsc{Alfréd Rényi Institute of Mathematics, Reáltanoda u. 13-15, H-1053 Budapest, Hungary and Eötvös Loránd University, Institute of Mathematics, Pázmány Péter s. 1/c, 1117 Budapest, Hungary}\\
\textit{Email address:} \texttt{sakkboszi@gmail.com}\\

\bigskip

\noindent
\textsc{Máté Pálfy}\\

\textsc{Alfréd Rényi Institute of Mathematics, Reáltanoda u. 13-15, H-1053 Budapest, Hungary and Eötvös Loránd University, Institute of Mathematics, Pázmány Péter s. 1/c, 1117 Budapest, Hungary}\\
\textit{Email address:} \texttt{palfymateandras@gmail.com}
\end{document}